\documentclass[reqno]{amsart}
\title{Periodicity of two-color partitions and their limits}
\usepackage{amsmath,amssymb,hyperref}
\hypersetup{hidelinks}
\theoremstyle{definition}
\newtheorem{definition}{Definition}
\theoremstyle{plain}
\newtheorem{lemma}      {Lemma}
\newtheorem{theorem}    {Theorem}
\newtheorem{corollary}  {Corollary}
\newtheorem{conjecture} {Conjecture}
\theoremstyle{remark}
\newtheorem{remark}{{\bf Remark}}
\numberwithin{equation}{section}
 \newcommand{\Mod}[1]{\ (\mathrm{mod}\ #1)}
\newcommand{\fr}{\frac}
\newmuskip\pFqskip
\mathchardef\pFcomma=\mathcode`, 
\newcommand*\pFq[5]{%
  \begingroup
  \begingroup\lccode`~=`,
  \lowercase{\endgroup\def~}{\pFcomma\mkern\pFqskip}%
 \mathcode`,=\string"8000
 {}_{#1}\phi_{#2}\biggl[\genfrac..{0pt}{}{#3}{#4};#5\biggr]%
 \endgroup
 }

\author[G. E. Andrews]{George E. Andrews}
\address{Department of Mathematics, The Pennsylvania State University, University Park, Pennsylvania 16802, USA}
\email{andrews@math.psu.edu}
\thanks{The first author was partially supported by Simons Foundation Grant 633284.}

\author[M. El Bachraoui]{Mohamed El Bachraoui}
\address{Department of Mathematical Sciences, United Arab Emirates University, P.O. Box 15551, Al Ain, United Arab Emirates}
\email{melbachraoui@uaeu.ac.ae}
\thanks{The second author is the corresponding author.}

\date{\today}

\begin{document}
\begin{abstract}
In this paper we study the periodicity of three weighted two-color partition
functions $F_k(q)$, $G_k(q)$, and $H_k(q)$, associated with partitions
whose smallest part is odd. For each fixed $k\ge2$, we prove that the
coefficients of $G_k(q)$ are periodic as integers with period
$2N_k$, where $N_k=\operatorname{lcm}(1,3,\ldots,2k-3)$.
In contrast, the coefficients of $H_k(q)$ are eventually periodic
modulo $m\ge2$ if and only if $m=2$.
We also establish representations and limits connecting these families
to Ramanujan's third-order mock theta function and a partial theta
function. The coefficients of the partial theta limit are not
eventually periodic modulo any integer $m\ge2$.
\end{abstract}
\maketitle
\section{Introduction and Results}\label{sec introduction}
We use the following standard notation from the theory of $q$-series~\cite{Andrews, Gasper-Rahman}
\[
(a;q)_0 = 1,\  (a;q)_n = \prod_{j=0}^{n-1} (1-aq^j),\quad
(a;q)_{\infty} = \prod_{j=0}^{\infty} (1-aq^j),
\]
\[
(a_1,\ldots,a_k;q)_n = \prod_{j=1}^k (a_j;q)_n,\
(a_1,\ldots,a_k;q)_{\infty} = \prod_{j=1}^k (a_j;q)_{\infty}.
\]
Integer partitions in which each part may occur in two colors have been
studied extensively in recent years. For related work, see for
instance~\cite{Andrews 1987, Andrews 2021, Andrews-Bachraoui positive, Andrews-ElBachraoui-cong, Andrews-Kumar, Banerjee-et-al, Chern-Wang}.
In this paper we consider partitions in two colors, blue and red,
with odd smallest part, together with three weighted companions.
Our main goal is to study the periodicity of their coefficients.
We distinguish periodicity of integer sequences from periodicity
modulo an integer $m\ge2$.

The families $G_k(q)$ and $H_k(q)$ have different periodicity
properties. For every $k\ge2$, the coefficients of $G_k(q)$
are periodic as integers. The coefficients of $H_k(q)$ are
periodic modulo $2$ and are not eventually periodic modulo
any integer $m\ge3$. We give explicit period bounds.

Another reason for studying these functions is their connection
with mock and partial theta functions. Banerjee, Bringmann, and
Keith showed that $F_k(q)$ converges coefficientwise to Ramanujan's
third-order mock theta function $q\omega(q)$. Their work also
gives a finite rational representation of $F_k(q)$
\cite[Lemma 3.1]{Banerjee-et-al}.
We establish corresponding representations for $G_k(q)$ and $H_k(q)$,
which converge coefficientwise to the partial theta function $qg(q)$.
For each fixed $k$, the coefficients of these series agree with those
of their limits through $q^{2k}$. These identities allow us to compare
the periodicity of $F_k(q)$, $G_k(q)$, and $H_k(q)$ with that of their limits.

We introduce our unweighted sequence in the following definition (which is the case $m=1$ of~\cite[Definition 2.1]{Andrews-Bachraoui positive}).
\begin{definition}
Let $k$ be a fixed positive integer. For a positive integer $n$, let $\mathcal{C}(k,n)$ denote the set
of two-color partitions $\pi(n)$ of $n$ in which:
\begin{itemize}
\item the smallest part $s(\pi)$ is odd and occurs at least once in blue,
\item every even blue part is at least $2k-1$ greater than $s(\pi)$,
\item the even parts of the same color are distinct.
\end{itemize}
Set $C(k,n)=|\mathcal{C}(k,n)|$ for $n\ge1$ and $C(k,0)=0$. The generating
function is $C_k(q)=\sum_{n\ge0}C(k,n)q^n$.
Letting $q^{2n+1}\fr{(-q^{2n+2k};q^2)_\infty}{(q^{2n+1};q^2)_\infty}$ generate the blue parts and
$\fr{(-q^{2n+2};q^2)_\infty}{(q^{2n+1};q^2)_\infty}$ generate the red parts, we have
\begin{equation}\label{gen C}
C_{k}(q)
=\sum_{n\geq 0} q^{2n+1} \fr{(-q^{2n+2k},-q^{2n+2};q^2)_\infty}{(q^{2n+1};q^2)_\infty^2}.
\end{equation}
\end{definition}
We note that congruence properties of the unweighted functions $C_k(q)$ for $k=1,2,3$ (modulo $2$ and $4$),
as well as conjectures on Ramanujan-type congruences for the limiting coefficients of $\lim_{k\to\infty}C_k(q)$, were recently investigated in~\cite{Andrews-ElBachraoui-cong}.

We now introduce the following three weighted companions of $C(k,n)$.
\begin{definition}
Let $k$ be a fixed positive integer. For a positive integer $n$,
let $F(k,n)$, $G(k,n)$, and $H(k,n)$ be the sums of the weights
$(-1)^i$, $(-1)^j$, and $(-1)^h$, respectively, over the partitions
in $\mathcal{C}(k,n)$. Here $i$ is the number of even parts,
$j$ is the number of red parts, and $h$ is the number of even parts
plus the number of red odd parts. We set
$F(k,0)=G(k,0)=H(k,0)=0$. Then
\begin{equation}\label{gen F}
F_{k}(q):= \sum_{n\geq 0}  F(k,n) q^n
= \sum_{n\geq 0} q^{2n+1} \fr{(q^{2n+2k},q^{2n+2};q^2)_\infty}{(q^{2n+1};q^2)_\infty^2},
\end{equation}
\begin{equation}\label{gen G}
 G_{k}(q) := \sum_{n\geq 0}  G(k,n) q^n
= \sum_{n\geq 0} q^{2n+1} \fr{(-q^{2n+2k},q^{2n+2};q^2)_\infty}{(q^{2n+1},-q^{2n+1};q^2)_\infty},
\end{equation}
\begin{equation}\label{gen H}
H_{k}(q):= \sum_{n\geq 0} H(k,n) q^n
= \sum_{n\geq 0}\fr{q^{2n+1} (q^{2n+2k},q^{2n+2};q^2)_\infty}{(-q^{2n+1},q^{2n+1};q^2)_\infty}.
\end{equation}
\end{definition}
The sequence $F(k,n)$ has been extensively studied in~\cite{Andrews-Bachraoui positive, Banerjee-et-al}.
In particular, the authors proved that $F(k,n)\geq 0$ for $k\in\{1,2,3,4\}$ and conjectured that $F(k,n)\geq 0$
for all $k,n$, see~\cite[Corollary 2.3, Theorem 2.6, Conjecture 2.8]{Andrews-Bachraoui positive}.
Banerjee, Bringmann, and Keith confirmed this for $k\in\{5,6,7,8,9,10\}$~\cite[Theorems 1.2--1.3]{Banerjee-et-al}. The conjecture was recently proved by Chern and Wang~\cite{Chern-Wang}.

For power series $A(q)$ and a nonnegative integer $N$, we write
$[q^N]A(q)$ for the coefficient of $q^N$ in $A(q)$.
For power series $A(q)$ and $B(q)$ and an integer $M\ge1$, the notation
$A(q)\equiv B(q)\Mod{M}$ means that $[q^N]A(q)\equiv [q^N]B(q)\Mod{M}$ for all $N\ge0$.
Furthermore, for an integer $m\ge2$, a sequence $\{a(n)\}_{n\ge0}$ is said to be \emph{eventually periodic modulo $m$} with period $T\ge1$ if there exists an
integer $N_0\ge0$ such that
\[
a(n+T)\equiv a(n)\Mod{m}\qquad\text{for all $n\ge N_0$.}
\]
When this holds with $N_0=0$, we simply say that the sequence is
\emph{periodic modulo $m$}. For integer sequences, we use
\emph{periodic} if $a(n+T)=a(n)$ for all $n\ge0$.
It is worth noting that combining the elementary fact $1-q\equiv 1+q\Mod{2}$ with \eqref{gen C}--\eqref{gen H}, we immediately get
the following useful congruences.
\begin{corollary}\label{cor all}
For any positive integer $k$, we have
\begin{equation*}
C_k(q)\equiv F_k(q) \equiv G_k(q) \equiv H_k(q) \Mod{2}.
\end{equation*}
\end{corollary}
We recall the following closed form and limiting identity for
$F_k(q)$, established by Banerjee, Bringmann, and Keith
\cite[Theorems 1.4, Lemma 3.2, and Corollary 1.6]{Banerjee-et-al}:
\begin{equation}\label{Fk-closed}
F_{k}(q) =\sum_{n\geq 0}\fr{(q^{2k-1};q^2)_n q^{n+1}}{(q;q^2)_{n+1}},
\end{equation}
\begin{equation}\label{Fk-limit}
\lim_{k\to\infty} F_{k}(q) = q \omega(q).
\end{equation}
In particular, letting $k\to\infty$ in \eqref{Fk-closed} gives
\begin{equation}\label{omega-shifted}
q\omega(q)=\sum_{n\geq 0}\fr{q^{n+1}}{(q;q^2)_{n+1}}.
\end{equation}
We also have the coefficient identity
\begin{equation}\label{coeff mock-Fk}
[q^m]\big( q\omega (q)-F_k(q) \big) = 0\ \text{for $1\leq m\leq 2k$},
\end{equation}
where $\omega(q)$ is Ramanujan's mock theta function~\cite{Andrews-Berndt V}
\[
\omega(q) := \sum_{n\geq 0}\fr{q^{2n(n+1)}}{(q;q^2)_{n+1}^2}.
\]
Writing $\omega(q)=\sum_{n\ge0}a_\omega(n)q^n$, we recall that Wang proved
$a_\omega(2n+1)\equiv0\pmod{2}$ and that $a_\omega(2n)$ is odd if and only if
$3n+1$ is a square~\cite{Wang-parity}.
Below we give another proof that the coefficients of $q\omega(q)$ are not
eventually periodic modulo $2$. We leave the corresponding question modulo
odd primes as a conjecture in Section~\ref{sec conjectures}.

Let
\begin{equation}\label{def g}
 g(q) := \sum_{n\geq 0}(-1)^n q^{2n(3n+2)}(1+q^{4n+2}).
\end{equation}
We will prove the following analogues of (1.5), (1.6), and (1.8)
for the functions $G_k(q)$ and $H_k(q)$, with $q\omega(q)$
replaced by the partial theta function $qg(q)$.
\begin{theorem}\label{partial-related GHk}
Let $k$ be a positive integer. Then
\begin{align}
G_k(q) &= \sum_{n\geq 0}\fr{(-q^{2k-1};q^2)_n q^{n+1}}{(-q;q^2)_{n+1}} \label{Gk-closed} \\
H_k(q) &= \sum_{n\geq 0}\fr{(q^{2k-1};q^2)_n q^{n+1}}{(-q;q^2)_{n+1}},\label{Hk-closed} \\
\lim_{k\to\infty} G_{k}(q) &= q g(q) \label{Gk-limit} \\
\lim_{k\to\infty} H_{k}(q) &= q g(q)\label{Hk-limit},
\end{align}
and
\begin{align}
[q^m]\big( q g (q)-G_k(q) \big) &= 0\ \text{for $1\leq m\leq 2k$} \label{coeff g-Gk} \\
[q^m]\big( q g (q)-H_k(q) \big) &= 0\ \text{for $1\leq m\leq 2k$} .\label{coeff g-Hk}
\end{align}
\end{theorem}

We now give the precise statements of our periodicity results.
For $k\ge2$, write
\begin{equation}\label{Nk-intro}
N_k:=\operatorname{lcm}(1,3,5,\ldots,2k-3).
\end{equation}
The coefficient $G(k,n)$ is the difference between the numbers of
partitions in $\mathcal{C}(k,n)$ having an even and an odd number of red
parts. Thus, the periodicity of $G(k,n)$ describes the cancellation
between these two classes of partitions. It also gives information
about the parity of the unweighted partition numbers $C(k,n)$.
Our first result shows that the coefficients of $G_k(q)$ are
periodic as integers, with a period that does not depend on a modulus.
\begin{theorem}\label{thm G integer periodicity}
Let $k\ge2$. Then
\begin{equation}\label{G integer periodicity polynomial}
(1-q^{2N_k})G_k(q)\in\mathbb Z[q].
\end{equation}
Consequently,
\[
G(k,n+2N_k)=G(k,n)\qquad(n\ge0).
\]
\end{theorem}
Combining Theorem~\ref{thm G integer periodicity} with
Corollary~\ref{cor all}, we obtain an improved period bound modulo $2$
for all four families.
\begin{corollary}\label{cor mod2 periodicity intro}
Fix $k\ge2$. Then the coefficient sequences of $C_k(q)$, $F_k(q)$,
$G_k(q)$ and $H_k(q)$ are all periodic modulo $2$ from $n=0$,
with period dividing $2N_k$.
\end{corollary}
\medskip
\noindent\textbf{Example.}
Take $k=3$, so that $N_3=3$. From Theorem~\ref{partial-related GHk},
we obtain
\[
G_3(q)=\frac{q(1+q^2)}{1-q^6}.
\]
The first coefficients of the three series are
\[
\begin{aligned}
(C(3,n))_{n=0}^{11}&=(0,1,2,5,8,14,24,39,60,95,144,214),\\
(F(3,n))_{n=0}^{11}&=(0,1,2,3,4,6,8,9,12,15,16,20),\\
(G(3,n))_{n=0}^{11}&=(0,1,0,1,0,0,0,1,0,1,0,0).
\end{aligned}
\]
Thus their coefficients modulo $2$ repeat the pattern
$(0,1,0,1,0,0)$, with period $6=2N_3$.

The family $H_k(q)$ has different periodicity properties. We obtain the
following classification.
\begin{theorem}\label{thm H complete modular}
Let $k\ge2$ and let $m\ge2$ be integers. The coefficients of $H_k(q)$
are eventually periodic modulo $m$ if and only if $m=2$.
For $m=2$, the coefficients are periodic from $n=0$, with period
$2N_k$.
\end{theorem}

The case $k=1$ is different. We recall the following result.
\begin{theorem}\label{thm F1G1-notperiodic}
The weighted functions $F_1(q)$ and $G_1(q)$ are not eventually periodic modulo $2$.
\end{theorem}

Although the coefficients of each $G_k(q)$ are periodic as
integers, their limiting series has quite different behavior.
\begin{theorem}\label{thm limit nonperiodic intro}
Let $m\ge2$ be an integer. Then the coefficients of the partial theta series $qg(q)$ are not eventually periodic modulo $m$.
\end{theorem}
The contrast between Theorem~\ref{thm G integer periodicity} and
Theorem~\ref{thm limit nonperiodic intro} shows that the integer
periodicity of $G_k(q)$ is lost in the limit $qg(q)$.

Finally, let
\begin{equation}\label{def C-limit}
C(q):=\lim_{k\to\infty}C_k(q)=\sum_{n\ge0} q^{2n+1}\frac{(-q^{2n+2};q^2)_\infty}{(q^{2n+1};q^2)_\infty^2},
\end{equation}
and write $C(q)=\sum_{n\ge0}c(n)q^n$.
\begin{corollary}\label{cor C omega g mod2}
We have
\[
q\omega(q)\equiv qg(q)\equiv C(q) \Mod{2}.
\]
In particular, the coefficients of $q\omega(q)$ and the coefficients $c(n)$ are not eventually periodic modulo $2$.
\end{corollary}
\section{Proof of Theorem~\ref{partial-related GHk}}\label{sec proof partial-related}
Recall  the definition of the basic hypergeometric series~\cite[Eq. (1.2.22)]{Gasper-Rahman}
\[
\pFq{2}{1}{a,b}{c}{q, z}:= \sum_{n\geq 0} \fr{(a,b;q)_n z^n}{(q,c;q)_n}.
\]
Heine's first transformation~\cite[(III.1)]{Gasper-Rahman} states that
\begin{equation}\label{Heine-1}
\pFq{2}{1}{a,b}{c}{q, z}
= \fr{(b,az;q)_\infty}{(c,z;q)_\infty}\pFq{2}{1}{c/b,z}{az}{q, b}
\end{equation}
and the Rogers--Fine identity~\cite[Eq. (2.7)]{Andrews 1981} states that
\begin{equation}\label{Rogers-Fine}
\sum_{n\geq 0}\fr{(\alpha;q)_n \tau^n}{(\beta;q)_n}
=\sum_{n\geq 0}\fr{(\alpha;q)_n (q\alpha\tau/\beta;q)_n \beta^n \tau^n q^{n^2-n}(1-\alpha\tau q^{2n})}{(\beta;q)_n (\tau;q)_{n+1}}.
\end{equation}
We will require the following partial theta identity~\cite[Eq. (1.5)]{Andrews-Warnaar}
\begin{equation}\label{marvelous}
\sum_{n\geq 0} \fr{q^{n}}{(-q;q^2)_{n+1}} = \sum_{n\geq 0} (-1)^n q^{2n(3n+2)}(1+q^{4n+2})
\end{equation}
and the following identity of Ramanujan~\cite[Entry 9.5.1]{Andrews-Berndt I}
\begin{equation}\label{Entry951}
\sum_{n\geq 0}\fr{(-1)^n a^{2n} q^{n(n+1)}}{(-aq;q^2)_{n+1}} = \sum_{n\geq 0} a^{3n} q^{3n^2 +2n}(1-aq^{2n+1}).
\end{equation}
We are now ready to prove the theorem.
The limit~\eqref{Gk-limit} follows from~\eqref{Gk-closed} by letting $k\to\infty$ and applying~\eqref{marvelous}.
As for~\eqref{Gk-closed},
using ~\eqref{Heine-1} with $q\to q^2$ and $(a,b,c,z)=(-q,q,-q^{2k},q^2)$, we get
\begin{align}
G_k(q)
&= \sum_{n\geq 0} \fr{q^{2n+1} (q^{2n+2}, -q^{2n+2k};q^2)_\infty}{(q^{2n+1},-q^{2n+1};q^2)_\infty} \nonumber \\
&=q\fr{(q^2,-q^{2k};q^2)_\infty}{(q,-q;q^2)_\infty} \sum_{n\geq 0}\fr{ q^{2n} (q,-q;q^2)_{n}}{(q^2,-q^{2k};q^2)_n} \nonumber \\
&=q\fr{(q^2,-q^{2k};q^2)_\infty}{(q,-q;q^2)_\infty} \pFq{2}{1}{-q,q}{-q^{2k}}{q^2, q^{2}} \nonumber \\
&=q\fr{(q^2,-q^{2k};q^2)_\infty}{(q,-q;q^2)_\infty}
\fr{(q,-q^{3};q^2)_\infty}{(-q^{2k},q^{2};q^2)_\infty}\pFq{2}{1}{-q^{2k-1},q^{2}}{-q^{3}}{q^2, q} \nonumber \\
&=\fr{q}{1+q}
\sum_{n\geq 0} \fr{(-q^{2k-1};q^2)_n q^n}{(-q^3;q^2)_n}, \label{id-Gk}
\end{align}
which gives~\eqref{Gk-closed}.

We now prove~\eqref{coeff g-Gk}. Applying~\eqref{Rogers-Fine} to~\eqref{id-Gk} with $q\to q^2$ and $(\alpha,\beta,\tau)=(-q^{2k-1},-q^3,q)$, we obtain
\begin{align*}
G_k(q)
&= \fr{q}{1+q} \sum_{n\geq 0}\fr{(-q^{2k-1};q^2)_n (q^{2k-1};q^2)_n (-1)^n q^{2n^2 +2n}(1+q^{2k+4n})}{(-q^3;q^2)_n (q;q^2)_{n+1}} \\
&= q\sum_{n\geq 0}\fr{(q^{4k-2};q^4)_n (-1)^n q^{2n^2 +2n}(1+q^{2k+4n})}{(-q,q;q^2)_{n+1}} \\
&= \fr{q(1+q^{2k})}{1-q^2} + q\sum_{n\geq 1}\fr{(q^{4k-2};q^4)_n (-1)^n q^{2n^2 +2n}(1+q^{2k+4n})}{(q^2;q^4)_{n+1}} \\
&\equiv \fr{q}{1-q^2} + q\sum_{n\geq 1}\fr{(-1)^n q^{2n^2 +2n}}{(q^2;q^4)_{n+1}} \Mod{q^{2k+1}} \\
&=q\sum_{n\geq 0}\fr{(-1)^n q^{2n^2 +2n}}{(q^2;q^4)_{n+1}} \Mod{q^{2k+1}} \\
&=q \sum_{n\geq 0} (-1)^n q^{6n^2+4n}(1+q^{4n+2}) \Mod{q^{2k+1}}\\
&= q g(q) \Mod{q^{2k+1}},
\end{align*}
where the penultimate step follows from~\eqref{Entry951} applied with $q\to q^2$ and $a=-1$.
This completes the proof of~\eqref{coeff g-Gk}.

We next consider $H_k(q)$. The identity~\eqref{id-Hk} below proves
\eqref{Hk-closed}. Moreover, \eqref{gen G} and \eqref{gen H} give
\[
\lim_{k\to\infty} H_k(q)=\lim_{k\to\infty} G_k(q).
\]
Hence~\eqref{Gk-limit} yields~\eqref{Hk-limit}.

To establish~\eqref{coeff g-Hk}, we proceed as above.
With the help of~\eqref{Heine-1} and~\eqref{Rogers-Fine}, we get
\begin{align}
H_k(q) &= \sum_{n\geq 0}\fr{q^{2n+1}(q^{2n+2k},q^{2n+2};q^2)_\infty}{(-q^{2n+1},q^{2n+1};q^2)_\infty} \nonumber \\
&=q \fr{(q^{2k},q^2;q^2)_\infty}{(-q,q;q^2)_\infty} \pFq{2}{1}{-q,q}{q^{2k}}{q^2, q^2} \\
&=q \fr{(q^{2k},q^2;q^2)_\infty}{(-q,q;q^2)_\infty}
\fr{(q,-q^3;q^2)_\infty}{(q^2,q^{2k};q^2)_\infty} \pFq{2}{1}{q^{2k-1},q^2}{-q^3}{q^2, q} \nonumber \\
&= \fr{q}{1+q} \sum_{n\geq 0}\fr{(q^{2k-1};q^2)_n q^n}{(-q^3;q^2)_n} \label{id-Hk} \\
&= \fr{q}{1+q} \sum_{n\geq 0}\fr{(q^{2k-1};q^2)_n (-q^{2k-1};q^2)_n (-1)^n q^{2n^2 +2n}(1-q^{2k+4n})}{(-q^3;q^2)_n (q;q^2)_{n+1}} \nonumber \\
&= q\sum_{n\geq 0}\fr{(q^{4k-2};q^4)_n (-1)^n q^{2n^2 +2n}(1-q^{2k+4n})}{(-q,q;q^2)_{n+1}} \nonumber \\
&= \fr{q(1-q^{2k})}{1-q^2} + q\sum_{n\geq 1}\fr{(q^{4k-2};q^4)_n (-1)^n q^{2n^2 +2n}(1-q^{2k+4n})}{(q^2;q^4)_{n+1}} \nonumber \\
&\equiv \fr{q}{1-q^2} + q\sum_{n\geq 1}\fr{(-1)^n q^{2n^2 +2n}}{(q^2;q^4)_{n+1}} \Mod{q^{2k+1}} \nonumber \\
&=q\sum_{n\geq 0}\fr{(-1)^n q^{2n^2 +2n}}{(q^2;q^4)_{n+1}} \Mod{q^{2k+1}} \nonumber \\
&=q \sum_{n\geq 0} (-1)^n q^{6n^2+4n}(1+q^{4n+2}) \Mod{q^{2k+1}} \nonumber \\
&= q g(q) \Mod{q^{2k+1}}.
\end{align}
This confirms~\eqref{coeff g-Hk}.

The remaining sections are organized as follows. In
Section~\ref{sec proof G integer} we prove the integer periodicity of
$G_k(q)$, using a recurrence and two lemmas on its poles and polynomiality. In Section~\ref{sec proof H modular} we prove the
periodicity classification for $H_k(q)$. Section~\ref{sec proof k1}
contains the proofs for the case $k=1$ and the limiting functions.
Finally, Section~\ref{sec conjectures} contains some remarks and a conjecture.
\section{Proof of Theorem~\ref{thm G integer periodicity}}\label{sec proof G integer}
We first establish a recurrence that applies to both $G_k(q)$
and $H_k(q)$.
\begin{lemma}\label{lem paired recurrences}
For $k\ge1$ and $\varepsilon\in\{1,-1\}$, let
\[
U_k^{(\varepsilon)}(q)
=\sum_{n\ge0}\frac{q^{n+1}(-\varepsilon q^{2k-1};q^2)_n}
{(-q;q^2)_{n+1}}.
\]
Then
\begin{equation}\label{GH unified recurrence}
(1-q^{4k-2})U_{k+1}^{(\varepsilon)}(q)
=(1-\varepsilon q^{2k-2})U_k^{(\varepsilon)}(q)
+\varepsilon q^{2k-1}.
\end{equation}
In particular, $U_k^{(1)}(q)=G_k(q)$ and
$U_k^{(-1)}(q)=H_k(q)$.
\end{lemma}
\begin{proof}
Let $\varepsilon\in\{1,-1\}$. For $n\ge0$, put
\[
a_{k,n}^{(\varepsilon)}(q)
=\frac{q^n(-\varepsilon q^{2k-1};q^2)_n}{(-q;q^2)_n},
\qquad
b_{k,n}^{(\varepsilon)}(q)
=\frac{q^{n+1}(-\varepsilon q^{2k-1};q^2)_n}
{(-q;q^2)_{n+1}}.
\]
By the definition in the lemma,
$U_k^{(\varepsilon)}(q)=\sum_{n\ge0}b_{k,n}^{(\varepsilon)}(q)$.
Moreover, the definitions give
\[
a_{k,n+1}^{(\varepsilon)}(q)
=\frac{q(1+\varepsilon q^{2k+2n-1})}{1+q^{2n+1}}
 a_{k,n}^{(\varepsilon)}(q)
\]
and
\[
b_{k+1,n}^{(\varepsilon)}(q)
=\frac{1+\varepsilon q^{2k+2n-1}}
{1+\varepsilon q^{2k-1}}b_{k,n}^{(\varepsilon)}(q).
\]
Since $1-q^{4k-2}=(1-q^{2k-1})(1+q^{2k-1})$,
substitution gives
\begin{align*}
&(1-q^{4k-2})b_{k+1,n}^{(\varepsilon)}(q)
 -(1-\varepsilon q^{2k-2})b_{k,n}^{(\varepsilon)}(q)\\
&\hspace{2cm}=\varepsilon q^{2k-1}
\bigl(a_{k,n}^{(\varepsilon)}(q)-a_{k,n+1}^{(\varepsilon)}(q)\bigr).
\end{align*}
Summing over $n\ge0$ telescopes the right-hand side.
Indeed, $a_{k,0}^{(\varepsilon)}(q)=1$, and
\[
a_{k,n}^{(\varepsilon)}(q)\in q^n\mathbb Z[[q]],
\]
since each finite product in its definition has constant term $1$.
Thus $a_{k,n}^{(\varepsilon)}(q)$ tends coefficientwise to $0$
as $n\to\infty$. The sum is therefore $\varepsilon q^{2k-1}$,
which gives \eqref{GH unified recurrence}.
\end{proof}
From \eqref{Gk-closed}, we have
\[
G_2(q)=\frac{q}{1+q}\sum_{n\ge0}q^n
=\frac{q}{1-q^2}.
\]
For $k\ge2$, put
\[
T_k(q)=\frac{G_k(q)}{q}.
\]
Taking $\varepsilon=1$ in \eqref{GH unified recurrence}, we obtain
\begin{equation}\label{Rk G recurrence}
T_2(q)=\frac{1}{1-q^2},\qquad
(1-q^{4k-2})T_{k+1}(q)
=(1-q^{2k-2})T_k(q)+q^{2k-2}.
\end{equation}
In particular, each $T_k(q)$ is rational and belongs to
$\mathbb Z[[q^2]]$.

We first determine the possible poles of $T_k(q)$.
\begin{lemma}\label{lem T poles}
For every $k\ge2$, all poles of $T_k(q)$ are simple
and are zeros of $1-q^{2N_k}$.
\end{lemma}

\begin{proof}
Recall that $N_k=\operatorname{lcm}(1,3,\ldots,2k-3)$.
The assertion holds for $k=2$, since
\[
T_2(q)=\frac{1}{1-q^2}.
\]
By \eqref{Rk G recurrence}, any pole of $T_k(q)$ must be
$q=1$, $q=-1$, or a root of unity $\zeta$ such that
$\zeta^2$ has odd order $d\ge3$ dividing $2j-1$
for some $2\le j\le k-1$. In the latter case $d\mid N_k$.

We first consider $q=1$ and $q=-1$. If $T_j(q)$ has at
most a simple pole there, then
\[
(1-q^{2j-2})T_j(q)+q^{2j-2}
\]
is regular there, since $1-q^{2j-2}$ has a simple zero
at both points. The denominator $1-q^{4j-2}$ also has
a simple zero at these points. It follows from
\eqref{Rk G recurrence} that $T_{j+1}(q)$ has at most
a simple pole. This proves the assertion at $q=\pm1$.

Now let $\zeta^2$ have odd order $d\ge3$. In the recurrence
\[
T_{j+1}(q)=
\frac{(1-q^{2j-2})T_j(q)+q^{2j-2}}{1-q^{4j-2}},
\]
the denominator has a simple zero at $q=\zeta$ exactly when
\begin{equation}\label{pole denominator indices}
2j-1\equiv0\pmod d,
\quad\text{or equivalently}\quad
j\equiv\frac{d+1}{2}\pmod d.
\end{equation}
The factor $1-q^{2j-2}$ has a simple zero at $q=\zeta$
exactly when
\begin{equation}\label{pole numerator indices}
j\equiv1\pmod d.
\end{equation}
These two conditions cannot hold at the same index $j$.

For $j<(d+1)/2$, the denominator does not vanish, so
$T_j(q)$ is regular at $q=\zeta$ by induction from $T_2(q)$.
At $j=(d+1)/2$, the denominator has a simple zero;
therefore $T_{j+1}(q)$ has at most a simple pole.
For each integer $a\ge0$, the indices at which the
denominator vanishes are
\[
j=\frac{d+1}{2}+ad
\quad\text{and}\quad
j=\frac{d+1}{2}+(a+1)d.
\]
Between them lies the index $j=1+(a+1)d$, at which
$1-q^{2j-2}$ has a simple zero and the denominator
is nonzero. Thus, if $T_j(q)$ has at most a simple pole,
$T_{j+1}(q)$ is regular at $q=\zeta$.
At all other intervening indices the denominator is nonzero,
so the pole order cannot increase. Hence $T_j(q)$ is
regular before each index in \eqref{pole denominator indices},
and $T_{j+1}(q)$ has at most a simple pole afterward.
This proves by induction that every pole at $q=\zeta$
is simple.

Finally, any such $\zeta$ satisfies $\zeta^{2N_k}=1$,
because $d\mid N_k$. The same relation holds for
$\zeta=\pm1$. The lemma follows.
\end{proof}

The required polynomiality now follows at once.
\begin{lemma}\label{lem T polynomial}
For every $k\ge2$,
\[
(1-q^{2N_k})T_k(q)\in\mathbb Z[q].
\]
\end{lemma}

\begin{proof}
By Lemma~\ref{lem T poles}, all poles of $T_k(q)$
are simple zeros of $1-q^{2N_k}$. Hence
$(1-q^{2N_k})T_k(q)$ has no finite poles.
Since it is a rational function, it belongs to $\mathbb Q[q]$.
On the other hand, $T_k(q)\in\mathbb Z[[q^2]]$ by
\eqref{Rk G recurrence}. Therefore the polynomial has
integer coefficients, and the assertion follows.
\end{proof}

\begin{proof}[Proof of Theorem~\ref{thm G integer periodicity}]
By Lemma~\ref{lem T polynomial},
\[
(1-q^{2N_k})T_k(q)\in\mathbb Z[q].
\]

We now show by induction on $k$ that $T_k(q)=O(q^{-2})$
as $q\to\infty$. This holds for $k=2$, since
$T_2(q)=1/(1-q^2)$. Suppose that $T_k(q)=O(q^{-2})$.
Then
\[
(1-q^{2k-2})T_k(q)=O(q^{2k-4}).
\]
The numerator in \eqref{Rk G recurrence} is therefore
$O(q^{2k-2})$, while its denominator has degree $4k-2$.
Consequently,
\[
T_{k+1}(q)=
\frac{(1-q^{2k-2})T_k(q)+q^{2k-2}}{1-q^{4k-2}}
=O(q^{-2k})=O(q^{-2}).
\]
This completes the induction. It follows that the polynomial
$(1-q^{2N_k})T_k(q)$ has degree at most $2N_k-2$.

Since $G_k(q)=qT_k(q)$, we obtain
\[
(1-q^{2N_k})G_k(q)
=q(1-q^{2N_k})T_k(q)\in\mathbb Z[q],
\]
with degree at most $2N_k-1$. Since the polynomial on the left
has degree less than $2N_k$, the coefficient of $q^{n+2N_k}$
in $(1-q^{2N_k})G_k(q)$ is zero for every $n\ge0$.
This coefficient is
$G(k,n+2N_k)-G(k,n)$. Therefore,
\[
G(k,n+2N_k)=G(k,n)\qquad(n\ge0).
\]
This completes the proof.
\end{proof}
\section{Proof of Theorem~\ref{thm H complete modular}}\label{sec proof H modular}
We use the following consequence of Engstrom's results on
linear recurrences modulo arbitrary integers \cite[pp.~210, 218]{Engstrom}.
\begin{lemma}\label{lem recurrence periodicity}
Let $m\ge2$, $A(q)\in\mathbb Z[q]$, and $B(q)\in\mathbb Z[[q]]$,
with $A(0)=1$. If the coefficients of $A(q)B(q)$ are eventually
periodic modulo $m$, then the same is true of the coefficients of
$B(q)$.
\end{lemma}
Indeed, eventual periodicity gives, for some $T\ge1$ and
$P(q)\in\mathbb Z[q]$,
\[
(1-q^T)A(q)B(q)\equiv P(q)\pmod m.
\]
Since $(1-q^T)A(q)$ has constant term $1$, comparison of coefficients
shows that the coefficients of $B(q)$ satisfy a fixed linear
recurrence modulo $m$ for all sufficiently large indices.
Their residues agree with those of an integer sequence satisfying
the same recurrence. Engstrom's result therefore applies.
\begin{proof}[Proof of Theorem~\ref{thm H complete modular}]
We use \eqref{GH unified recurrence} with $\varepsilon=-1$,
so that $U_k^{(-1)}(q)=H_k(q)$.
By Corollary~\ref{cor mod2 periodicity intro}, the coefficients of
$H_k(q)$ are periodic modulo $2$ from $n=0$ for every $k\ge2$.

Let $m\ge3$. We first show that $H_2(q)$ is not eventually periodic
modulo $m$. From \eqref{Hk-closed} with $k=1$ and the classical false
theta identity \cite[Eq.~(1.1d)]{Andrews-Warnaar},
\begin{equation}\label{H1 false theta}
H_1(q)=q\sum_{n\ge0}\frac{q^n(q;q^2)_n}{(-q;q^2)_{n+1}}
=q\sum_{n\ge0}(-1)^nq^{2n(n+1)}.
\end{equation}
Taking $k=1$ and $\varepsilon=-1$ in
\eqref{GH unified recurrence} yields
\begin{equation}\label{H2 false theta}
(1-q^2)H_2(q)
=2H_1(q)-q
=q+2\sum_{n\ge1}(-1)^nq^{2n(n+1)+1}.
\end{equation}
For $n\ge1$, the coefficient $2(-1)^n$ of
$q^{2n(n+1)+1}$ is nonzero modulo $m$. The difference between
the exponents corresponding to $n+1$ and $n$ is $4(n+1)$,
which tends to infinity. Thus the nonzero coefficients of the
series on the right of \eqref{H2 false theta} have unbounded
gaps, and the series is not eventually periodic modulo $m$.
Since multiplying an eventually periodic series by $1-q^2$
preserves eventual periodicity,
$H_2(q)$ cannot be eventually periodic modulo $m$.

Now suppose that $H_k(q)$ were eventually periodic modulo $m$
for some $k\ge3$. Taking $\varepsilon=-1$ and replacing $k$ by $k-1$
in \eqref{GH unified recurrence} gives
\[
(1+q^{2k-4})H_{k-1}(q)
=(1-q^{4k-6})H_k(q)+q^{2k-3}.
\]
The coefficients of the right-hand side are eventually periodic
modulo $m$. We apply Lemma~\ref{lem recurrence periodicity} with
\[
A(q)=1+q^{2k-4},\qquad B(q)=H_{k-1}(q).
\]
Since $k\ge3$, we have $A(0)=1$. The lemma therefore shows that
the coefficients of $H_{k-1}(q)$ are eventually periodic modulo $m$. Repeating this argument gives eventual periodicity of
$H_2(q)$ modulo $m$, a contradiction. Hence $H_k(q)$ cannot be
eventually periodic modulo $m$ for any $k\ge2$ and $m\ge3$.
\end{proof}
\section{Proof of Theorems~\ref{thm F1G1-notperiodic}--\ref{thm limit nonperiodic intro} and Corollary~\ref{cor C omega g mod2}}\label{sec proof k1}
We recall the following result from \cite[Lemma 1]{Andrews-ElBachraoui-cong}.
\begin{lemma}\label{lem:F1}
For $m\ge1$ we have
\[
[q^m]\,F_1(q)=d(2m-1),
\]
where $d(n)$ denotes the number of positive divisors of $n$.
\end{lemma}
\begin{proof}[Proof of Theorem~\ref{thm F1G1-notperiodic}]
To apply this lemma, note that~\eqref{Fk-closed} with $k=1$ gives
\[
F_1(q)=\sum_{n\ge0}\frac{q^{n+1}}{1-q^{2n+1}},
\]
which is the Lambert series in~\cite[Lemma 1]{Andrews-ElBachraoui-cong}.
By Lemma~\ref{lem:F1}, we have $[q^m]F_1(q)\equiv 1\pmod{2}$ if and only if $2m-1$ is a square.
Since the indices $m$ for which $2m-1$ is a square have unbounded gaps, the function $F_1(q)$ is not eventually periodic modulo $2$.
As for $G_1(q)$,
combining Corollary~\ref{cor all} with the fact that the function $F_1(q)$ is not eventually periodic modulo $2$,
we deduce that neither is $G_1(q)$.
\end{proof}
We next consider the limiting series.
\begin{proof}[Proof of Theorem~\ref{thm limit nonperiodic intro}]
Using \eqref{def g}, we can write
\[
qg(q)=\sum_{n\ge0}(-1)^n\big(q^{6n^2+4n+1}+q^{6n^2+8n+3}\big).
\]
Thus the coefficient of $q^m$ in $qg(q)$ lies in $\{0,\pm1\}$, and is nonzero precisely when
$m\in\{6n^2+4n+1,\ n\ge0\}\cup \{6n^2+8n+3,\ n\ge 0\}$.
Note that for $n\ge0$ we have
\[
6n^2+4n+1\;<\;6n^2+8n+3\;<\;6(n+1)^2+4(n+1)+1,
\]
so the differences between successive nonzero exponents are
\[
(6n^2+8n+3)-(6n^2+4n+1)=4n+2\to\infty,
\]
\[
\big(6(n+1)^2+4(n+1)+1\big)-(6n^2+8n+3)=8n+8\to\infty.
\]
Hence the differences between consecutive nonzero coefficients of $qg(q)$ are unbounded.
For any integer $m\ge2$, the nonzero coefficients $\pm1$ remain nonzero modulo $m$, so $qg(q)$ has infinitely many nonzero
coefficients modulo $m$ with unbounded differences.
An eventually periodic sequence with infinitely many nonzero terms has
bounded gaps between consecutive nonzero terms. Thus $qg(q)$ cannot
have eventually periodic coefficients modulo $m$.
\end{proof}

We first prove a stabilization lemma.
\begin{lemma}\label{lem C stabilization}
For each $k\ge1$ we have
\[
[q^m]\big(C(q)-C_k(q)\big)=0\qquad\text{for $0\le m\le 2k$.}
\]
Equivalently, $C_k(q)\equiv C(q)\Mod{q^{2k+1}}$.
\end{lemma}
\begin{proof}
From \eqref{gen C} and \eqref{def C-limit} we have
\[
C(q)-C_k(q)=\sum_{n\ge0} q^{2n+1}\frac{(-q^{2n+2};q^2)_\infty}{(q^{2n+1};q^2)_\infty^2}\Big(1-(-q^{2n+2k};q^2)_\infty\Big).
\]
The factor $1-(-q^{2n+2k};q^2)_\infty$ is divisible by $q^{2n+2k}$.
Therefore the $n$th summand has lowest degree $(2n+1)+(2n+2k)=4n+2k+1\ge 2k+1$, proving the claim.
\end{proof}
\begin{proof}[Proof of Corollary~\ref{cor C omega g mod2}]
Fix $m\ge0$ and choose $k>m/2$. From
\eqref{coeff mock-Fk} and \eqref{coeff g-Gk}, we have
\[
[q^m]F_k(q)=[q^m]q\omega(q),\qquad
[q^m]G_k(q)=[q^m]qg(q).
\]
Since $F_k(q)\equiv G_k(q)\Mod{2}$ by Corollary~\ref{cor all},
we obtain
\[
[q^m]q\omega(q)\equiv [q^m]qg(q)\pmod2.
\]
This proves $q\omega(q)\equiv qg(q)\Mod{2}$.

For the second congruence, Lemma~\ref{lem C stabilization}
gives $[q^m]C_k(q)=[q^m]C(q)$, and \eqref{coeff mock-Fk}
gives $[q^m]F_k(q)=[q^m]q\omega(q)$. Since
$C_k(q)\equiv F_k(q)\Mod{2}$, it follows that
\[
[q^m]C(q)\equiv [q^m]q\omega(q)\pmod2.
\]
Thus $C(q)\equiv q\omega(q)\Mod{2}$.
The nonperiodicity assertions follow from
Theorem~\ref{thm limit nonperiodic intro} and the congruences
just proved.
\end{proof}
\section{Further questions and conjectures}\label{sec conjectures}
We conclude with a few conjectures and remarks suggested by the results above.
\begin{remark}
The period $2N_k$ in Theorem~\ref{thm G integer periodicity}
need not be the least period. For example, when $k=5$,
the coefficients of $G_5(q)$ have period $70$, whereas
$2N_5=210$. We do not consider the least-period problem here.
\end{remark}
\begin{conjecture}\label{conj omega oddp}
For every odd prime $p$, the coefficients of $q\omega(q)$ are not eventually periodic modulo $p$.
\end{conjecture}
\begin{remark}
Corollary~\ref{cor C omega g mod2} proves nonperiodicity of
$q\omega(q)$ modulo $2$.
Congruence properties of mock theta functions have also been studied by
Ahlgren and Kim~\cite{AhlgrenKim2015} and Andersen~\cite{Andersen2014}.
Their results on linear congruences do not, by themselves, settle the
question of eventual periodicity considered here.
\end{remark}
\begin{remark}
In~\cite[Conjectures 1--2]{Andrews-ElBachraoui-cong} we conjectured that the coefficients $c(n)$ of $C(q)$
satisfy $c(8n+4)\equiv0\Mod{4}$ and $c(8n+6)\equiv0\Mod{8}$.
Besides, Corollary~\ref{cor C omega g mod2} shows that the sequence $c(n)$ is not eventually periodic modulo $2$.
It would be interesting to understand how these congruences along arithmetic progressions interact with the mod $2$ nonperiodicity.
\end{remark}

\noindent{\bf Data Availability Statement.\ }
Not applicable.

\bigskip

\noindent{\bf Declarations.\ }
The authors state that there is no conflict of interest.
\end{document}